\documentclass[reqno]{amsart}
\usepackage[utf8x]{inputenc}  
\usepackage{amssymb,microtype,pgfplots}

\usepackage{setspace}
\usepackage[left=2.8cm, right=2.8cm, bottom=2.5cm]{geometry}                 

\usepackage{graphicx} 
\usepackage{pgf,tikz}
\usetikzlibrary{arrows}
\usepackage{amssymb}
\usepackage{amsmath}
\usepackage{pdfsync}
\usepackage{mathrsfs}
\usepackage{hyperref} 
\usepackage{verbatim} 
\usepackage{epstopdf}
\usepackage{bbm} 
\usepackage[colorinlistoftodos,prependcaption,textsize=tiny]{todonotes}
\usepackage{xargs}
\usepackage{lmodern}

\def\R{\mathbb{R}}
\newcommand{\T}{\R/\Z}

\def\Z{\mathbb{Z}}
\def\C{\mathbb{C}}

\def\D{\mathcal{D}}

\newcommand{\F}{\mathfrak F}

\newcommand{\Hh}{\mathcal H}

\newcommandx{\emanuel}[2][1=]{\todo[linecolor=green,backgroundcolor=green!25,bordercolor=black,#1]{#2}}

\newcommandx{\diogo}[2][1=]{\todo[linecolor=orange,backgroundcolor=orange!25,bordercolor=orange,#1]{#2}}

\newcommandx{\mateus}[2][1=]{\todo[linecolor=blue,backgroundcolor=blue!25,bordercolor=blue,#1]{#2}}

\newcommandx{\danger}[2][1=]{\todo[linecolor=red,backgroundcolor=red!25,bordercolor=blue,#1]{#2}}

\renewcommand{\d}{\text{\rm d}}

\newtheorem{theorem}{Theorem}

\newtheorem{proposition}[theorem]{Proposition}
\newtheorem{lemma}[theorem]{Lemma}

\makeatletter
\DeclareFontFamily{U}{tipa}{}
\DeclareFontShape{U}{tipa}{m}{n}{<->tipa10}{}
\newcommand{\arc@char}{{\usefont{U}{tipa}{m}{n}\symbol{62}}}%

\newcommand{\arc}[1]{\mathpalette\arc@arc{#1}}

\newcommand{\arc@arc}[2]{%
  \sbox0{$\m@th#1#2$}%
  \vbox{
    \hbox{\resizebox{\wd0}{\height}{\arc@char}}
    \nointerlineskip
    \box0
  }%
}
\makeatother

\numberwithin{equation}{section}

\allowdisplaybreaks

\newcommand{\intav}[1]{\mathchoice {\mathop{\vrule width 6pt height 3 pt depth  -2.5pt
\kern -8pt \intop}\nolimits_{\kern -6pt#1}} {\mathop{\vrule width
5pt height 3  pt depth -2.6pt \kern -6pt \intop}\nolimits_{#1}}
{\mathop{\vrule width 5pt height 3 pt depth -2.6pt \kern -6pt
\intop}\nolimits_{#1}} {\mathop{\vrule width 5pt height 3 pt depth
-2.6pt \kern -6pt \intop}\nolimits_{#1}}}

\newcommand{\intavl}[1]{\mathchoice {\mathop{\vrule width 6pt height 3 pt depth  -2.5pt
\kern -8pt \intop}\limits_{\kern -6pt#1}} {\mathop{\vrule width 5pt
height 3  pt depth -2.6pt \kern -6pt \intop}\nolimits_{#1}}
{\mathop{\vrule width 5pt height 3 pt depth -2.6pt \kern -6pt
\intop}\nolimits_{#1}} {\mathop{\vrule width 5pt height 3 pt depth
-2.6pt \kern -6pt \intop}\nolimits_{#1}}}

\title[The sharper Erd\H{o}s--Tur\'an inequality]{The sharper Erd\H{o}s--Tur\'an inequality}

\author[Carneiro and Milinovich]{Emanuel Carneiro and Micah B. Milinovich}

\address{
ICTP - The Abdus Salam International Centre for Theoretical Physics\\
Strada Costiera, 11, I - 34151, Trieste, Italy}
\email{carneiro@ictp.it}

\address{Department of Mathematics, University of Mississippi, University, MS 38677, USA.}
\email{mbmilino@olemiss.edu}

\begin{document}

\begin{abstract}
We prove the sharp Erd\H{o}s--Tur\'an inequality for the equidistribution of the zeros of a polynomial in terms of its average size on the unit circle. The optimal constant is expressed in terms of a special value of a Dirichlet $L$-function, and equality holds exactly for polynomials whose zeros all coincide at a point of the unit circle. Our method uses tools from harmonic analysis, including extremal properties of Hilbert transforms. Using a variation of this method, we give a simple proof of the recent theorem of Shu and Wang, who proved a sharp inequality in terms of the maximum size of a polynomial on the unit circle.
\end{abstract}

\maketitle 

\section{Introduction}
In this paper, we continue the study, begun in \cite{C_etal_2021}, of the equidistribution of zeros of polynomials in the complex plane via methods from harmonic analysis. The setup is as follows. Let
\[
P(z) = \prod_{j=1}^N \big( z-\alpha_j\big) = z^N + a_{N-1} z^{N-1} + \cdots + a_0
\]
be a monic polynomial of degree $N$, with $a_0 \neq 0$ and roots $\alpha_j=\rho_j \, e^{2\pi i\theta_j}$. In their classical paper \cite{ET}, Erd\H{o}s and Tur\'an proved that if the size of $P(z)$ on the unit circle is small
and $a_0$ is not too small, then its roots cluster around the unit circle and
the angles $2\pi\theta_j$ become equidistributed as $N \to \infty$. Two suitable notions of size, or {\it height}, of a polynomial that are traditionally  considered in this problem are
$$H(P) := \max_{|z| =1} \, \frac{|P(z)|}{\sqrt{|a_0|}} \ \ \ {\rm and} \ \ \ h(P)  :=  \int_{0}^{1} \log^+\!\left(\frac{\big|P\big(e^{2\pi i \theta}\big)\big|}{\sqrt{|a_0|}} \right)\,\d\theta,$$
where  $\log^+\!x = \max\{\log x, 0\}$. Note that Parseval's identity yields
\[
\int_{0}^1 \big|P\big(e^{2\pi i \theta}\big)\big|^2\,\d\theta = 1 + |a_{N-1}|^2 + \cdots + |a_0|^2,
\] 
and it plainly follows that  $H(P) \geq 1$ and $h(P) \leq \log H(P)$. In particular, this means that the assumption that $h(P)$ is small is weaker than the assumption that $H(P)$ is small. The observation that the zeros cluster near  the unit circle is given, for instance, by the inequality \cite[Theorem 1]{S}
$$\sum_{j=1}^{N} \log \left(\max \left\{ \rho_j, \rho_j^{-1} \right\}\right) \leq 2\, h(P).$$

\smallskip

Here we focus on the equidistribution of the angles $2\pi\theta_j$. Given an interval $I$ in $\R/\Z$, we let $N(I;P)$ denote the number of zeros $\alpha_j = \rho_j \, e^{2\pi i \theta_j}$ for which $\theta_j \in I$. The distribution of the sequence $\{\theta_j\}_{j=1}^N$ is measured by its {\it discrepancy}, defined by
$$\mathcal{D}(P):= \sup_{I \subset \T} \Big| N(I; P) - |I| N\Big|,$$
where $|I|$ denotes the length of the interval $I$. In 1950, Erd\H{o}s and Tur\'an \cite{ET} proved that
\begin{equation}\label{20210227_14:46}
\mathcal{D}(P) \le C \sqrt{ N \log H(P)},
\end{equation}
initially with the constant $C = 16$. In 1954, Ganelius \cite{G} refined this inequality, establishing \eqref{20210227_14:46} with the constant $C = \sqrt{2\pi / k} =2.6190\ldots$, where $k=1/1^2 - 1/3^2 + 1/5^2 - \cdots =0.9159\ldots$ denotes Catalan's constant. The important work of Amoroso and Mignotte \cite{AM} in 1996 presents examples that show that the constant $C$ in \eqref{20210227_14:46} must be at least $\sqrt{2}$. In 2021, Shu and Wang \cite{ShuWang} established \eqref{20210227_14:46} with the sharp constant $C = \sqrt{2}$, using tools from potential theory and energy minimization.

\smallskip

Our first result is a simpler proof of the sharp version of \eqref{20210227_14:46}, using tools from harmonic analysis. 

\begin{theorem}[Sharp Erd\H{o}s--Tur\'an inequality]\label{Thm1}
Let $P$ be a monic polynomial of degree $N$ with $P(0)\ne 0$. Then
\begin{equation}\label{20261222_22:42}
\mathcal{D}(P) < \sqrt{2} \sqrt{ N \log H(P)}.
\end{equation}
This inequality is sharp in the sense that the constant $\sqrt{2}$ cannot be replaced by a smaller constant. 
\end{theorem}

\smallskip

There is a qualitatively stronger Erd\H{o}s--Tur\'an inequality, first obtained by Mignotte \cite{M} in 1992. He proved that 
\begin{equation}\label{20210227_14:47}
\mathcal{D}(P) \le C \sqrt{ N \,h(P)},
\end{equation}
with $C = \sqrt{2\pi / k} =2.6190\ldots$. In 2019, Soundararajan \cite{S} improved this result by establishing \eqref{20210227_14:47} with the constant $C = \frac{8}{\pi} = 2.5464\ldots$, whereas in our precursor paper \cite{C_etal_2021} we obtained \eqref{20210227_14:47} with $C = \frac{4}{\sqrt{\pi}} = 2.2567\ldots$. The quest for the sharp constant in this inequality remained open.

\medskip

Our methods via the Hilbert transform are also robust enough to allow a definitive answer for \eqref{20210227_14:47}. In order to state our result, let  $\chi_3$ denote the quadratic character modulo $3$, and $L(s, \chi_3)$ the associated Dirichlet $L$-function. For the particular example $P(z) = (z-1)^N$, one has $\mathcal{D}(P) = N$ and 
\begin{equation}\label{20210302_10:20}
h(P) =  N \int_{\T} \log^+\!\big|e^{2\pi i \theta} - 1\big| \,\d\theta = N \, \frac{ 3 \sqrt{3} \, L(2, \chi_3)}{4\pi},
\end{equation}
where the last identity is a result attributed to C.~J.~Smyth in a paper of D.~W.~Boyd \cite[Appendix 1]{B}. It is then convenient to define the constant 
$$\mathscr{C}  := \sqrt{\frac{4\pi}{3 \sqrt{3} \, L(2, \chi_3)}} = 1.75935\ldots\,.$$
One plainly sees from \eqref{20210302_10:20} that  \eqref{20210227_14:47} cannot hold with a constant smaller than $\mathscr{C}$. That it actually holds with the constant $\mathscr{C}$ is the main result of this paper.

\begin{theorem}[Sharper Erd\H{o}s--Tur\'an inequality]\label{Thm2}
Let $P$ be a monic polynomial of degree $N$ with $P(0)\ne 0$. The following inequality holds: 
$$\mathcal{D}(P) \le \sqrt{\frac{4\pi}{3 \sqrt{3} \, L(2, \chi_3)}}   \, \sqrt{ N \,h(P)}.$$
Equality holds if and only if $P(z) = (z - \alpha)^N$ for some $\alpha \in \C$ with $|\alpha| =1$. 
\end{theorem} 

A crucial ingredient in our proofs of Theorems \ref{Thm1} and \ref{Thm2} is the use of the Hilbert transform (over $\R$ and over $\T$) in the toolbox for the auxiliary estimates. This tool had already been introduced in our precursor \cite{C_etal_2021}, inspired by the framework of Soundararajan \cite{S}. There are two main new insights in this work in comparison to \cite{C_etal_2021} that allow our optimal results: (i) finer estimates in terms of the oscillation of the Hilbert transforms; (ii) the idea of splitting the analysis into multiple ranges and choosing a different (near-)extremal test function in each range (in \cite{C_etal_2021} we had one extremal test function for the whole unified range).

\smallskip

We give an overview of the main necessary tools from harmonic analysis in Section \ref{Sec2} and provide an outline of our proof strategy. We then proceed with the proofs of Theorems \ref{Thm1} and \ref{Thm2}. As we shall see, the proof of Theorem \ref{Thm2} is more delicate than the proof of Theorem \ref{Thm1}.

\section{Preliminaries and strategy outline}\label{Sec2}

\subsection{Some tools from harmonic analysis} Throughout this paper, functions defined on $\R$ shall be denoted by capital letters, while functions defined on $\R/\Z$ shall be denoted by lowercase letters. 

\smallskip

For $F \in L^1(\R)$ and $f  \in L^1(\R/\Z)$, we define their Fourier transforms $\widehat{F}:\R \to \C$ and $\widehat{f}:\Z \to \C$ by 
$$\widehat{F}(t) = \int_{-\infty}^{\infty} e^{- 2\pi i t x}\,F(x)\,\d x \ \ \ {\rm and} \ \ \ \widehat{f}(k) =  \int_{\R/\Z} e^{- 2\pi i k \theta}\,f(\theta)\,\d \theta,$$
respectively. This operator can be extended to a bounded operator from $L^p(\R)$ to $L^{p'}(\R)$ (resp.~from  $L^p(\R / \Z)$ to $L^{p'}(\Z)$), for $1 \leq p \leq 2$ and with $\frac{1}{p} + \frac{1}{p'} = 1$, being an isometry when $p=2$. 

\smallskip

The Hilbert transform $\mathcal{H}$ is another classical operator in harmonic analysis that can be considered for functions on $\R$ or $\R / \Z$, with a few equivalent definitions. For instance, as a singular integral, one defines
 \begin{equation}\label{20261219_23:53}
 \mathcal{H}(F)(x) = {\rm p.v.}\,\frac{1}{\pi}  \int_{\R} F(x - t) \,\frac{1}{t}\,\d t \ \ \ {\rm and} \ \ \ \mathcal{H}(f)(\theta) = {\rm p.v.}\, \int_{\R/\Z} f(\theta - \alpha) \,\cot(\pi \alpha)\,\d \alpha\,,
 \end{equation}
where p.v.~means that the integral should be understood as a Cauchy principal value. The classical theory of singular integrals tells us that these limits converge a.e.~for $F \in L^p(\R)$ and $f \in L^p(\R/\Z)$, if $1 \leq p < \infty$, defining bounded operators on $L^p(\R)$, resp.~$L^p(\R/\Z)$, if $1 < p < \infty$; see \cite[Chapters V and VI]{SW} or \cite[Chapter 4]{Graf_book}. For functions $F \in L^p(\R)$ and $f \in L^p(\R/\Z)$, for $1 < p \leq 2$, we also have
\begin{equation}\label{20210301_09:24}
\widehat{\mathcal{H}(F)}(t) = -i \, {\rm sgn}(t) \, \widehat{F}(t) \ \ \ {\rm and} \ \ \ \widehat{\mathcal{H}(f)}(k) = - i\, {\rm sgn}(k)\,\widehat{f}(k).
\end{equation}
In particular, the operator $\mathcal{H}: L^2(\R) \to L^2(\R)$ is an isometry. 

\smallskip

\noindent {\sc Remark:} It should be clear from the context whether we are using the Fourier transform and Hilbert transform on $\R$ or $\R/\Z$.

\smallskip

If $F \in L^{1}(\R)$, we can consider its periodization $f:\T \to \C$ given by 
$$f(\theta) = \sum_{n \in \Z} F(\theta +n).$$
In this case, $f \in L^1(\T)$ and we have $\widehat{f}(k) = \widehat{F}(k)$ for each $k \in \Z$. 

\smallskip

We now present our first auxiliary result.

\begin{proposition} \label{Prop3}
Let $F$ be absolutely continuous and compactly supported on $\R$, with $F' \in L^p(\R)$, for some $1 < p \leq 2$, and let $f(\theta) = \sum_{n \in \Z} F(\theta + n)$ be its periodization. Then $\Hh(F') \in L^1(\R)$ and, for a.e.~$\theta\in\T$, we have
\begin{equation}\label{20261218_02:52}
 \Hh(f')(\theta)=\sum_{n\in\Z}\Hh(F')(\theta+n).
\end{equation}
\end{proposition}
\begin{proof}
Since $\int_\R F'=0$, we have $\Hh(F')(x)=O(|x|^{-2})$ as
$|x|\to\infty$. Since $\Hh$ is bounded on $L^p(\R)$, we have $\Hh(F') \in L^p(\R)$, and we can conclude that $\Hh(F')\in L^1(\R)$. By \eqref{20210301_09:24}, we have
$\widehat{\Hh(F')}(t)=2\pi|t|\widehat F(t)$ for every $t\in\R$ because both sides are continuous. Since $F$ has compact support, note that $f' \in L^p(\T)$ and hence $ \Hh(f') \in L^p(\T)$. Another application of \eqref{20210301_09:24} yields $\widehat{\Hh(f')}(k) = 2\pi|k|\widehat{f}(k) = 2\pi|k|\widehat{F}(k)$. Hence both sides of \eqref{20261218_02:52} are integrable functions with the same Fourier coefficients.
\end{proof}

\subsection{Schur's observation} \label{Schur} By a simple observation due to Schur \cite{Schur}, in order to prove Theorems \ref{Thm1} and \ref{Thm2}, we may assume without loss of generality that the zeros of the polynomial are all on the unit circle. Indeed, letting $P(z) = \prod_{j=1}^N \big( z-\rho_j \,e^{2\pi i\theta_j}\big)$ as above, we may define $P_0(z) = \prod_{j=1}^N \big( z- e^{2\pi i\theta_j}\big)$ and observe that, for $|z| =1$, we have
$$\left| \frac{z}{\sqrt{\rho_j}} - \sqrt{\rho_j}\,e^{2\pi i \theta_j} \right|^2 \geq \big|z - e^{2\pi i \theta_j}\big|^2.$$
By multiplying over $j$, we find that $|P(z)|/\sqrt{|a_0|} \geq |P_0(z)|$ for $|z| =1$, and therefore that $H(P) \geq H(P_0)$ and $h(P) \geq h(P_0)$ (note that these inequalities are strict if any $\rho_j \neq 1$). 

\smallskip

Hence, from now on we assume that $\rho_j =1$ for $j = 1, 2, \ldots, N$, i.e., all the zeros are on the unit circle.

\subsection{Smoothed sums and Hilbert transforms} Throughout the paper, we let
\begin{equation}\label{20261220_17:48}
\psi(\theta) = \log|2 \sin(\pi \theta)|.
\end{equation}
Recall that its Fourier coefficients are given by $\widehat{\psi}(0) = 0$ and $\widehat{\psi}(k) = - \tfrac{1}{2|k|}$ for $k \neq 0$. Noting that 
\begin{equation}\label{20261218_02:04}
\log\big|P\big(e^{2 \pi i \theta}\big)\big| = \sum_{j=1}^{N} \psi(\theta - \theta_j)\,,
\end{equation}
we can deduce that
\begin{equation}\label{20261218_02:05}
 \int_{\R/\Z}\log\big|P\big(e^{2 \pi i \theta}\big)\big|\, \d \theta=0
 \quad\text{and}\quad
 \int_{\R/\Z}\Big|\log\big|P\big(e^{2 \pi i \theta}\big)\big| \Big|\, \d \theta=2h(P).
\end{equation}

\smallskip

For real-valued $f\in L^\infty(\R/\Z)$, we write
\[
 {\rm osc}(f):=\operatorname*{ess\,sup}(f)-\operatorname*{ess\,inf}(f)
        =2\inf_{c\in\R}\|f-c\|_\infty.
\]
The following result is one of the pillars of our strategy, bounding a smoothed discrepancy by the oscillation of a Hilbert transform times the height of the polynomial. We shall use estimate \eqref{20261218_19:20} below in the proof of Theorem \ref{Thm2}, and the slightly different strict estimate \eqref{20261221_00:43} in the proof of Theorem \ref{Thm1}.

\begin{lemma} \label{Lem3} Let $g$ be a real-valued and absolutely continuous function on $\R/\Z$, with $g'\in L^p(\R/\Z)$ for some $1 < p \leq 2$. 

\begin{itemize}
\item[(i)] If $\mathcal{H}(g') \in  L^\infty(\R/\Z)$, then
\begin{align}\label{20261218_19:20}
 \left|\sum_{j=1}^N g(\theta_j)-N\, \widehat g(0)\right|
 &\le \frac{h(P)}{\pi}\, {\rm osc}\big(\mathcal{H}(g')\big).
\end{align}
\item[(ii)] If $g'$ is not identically zero and  ${\rm ess\,sup}\big(\mathcal{H}(g')\big) < \infty$, we have the strict inequality
\begin{align}\label{20261221_00:43}
\sum_{j=1}^N g(\theta_j)-N\,\widehat g(0)
 & < \frac{\log H(P)}{\pi}\, {\rm ess\,sup}\big(\mathcal{H}(g')\big).
\end{align}
\end{itemize}
\end{lemma}
\begin{proof}
(i) Since $\psi \in L^{p'}(\R/\Z)$ and $\mathcal{H}(g')\in L^p(\R/\Z)$, the function $\psi*\mathcal{H}(g')$ is continuous. By comparing Fourier coefficients, we arrive at the identity
\[
 \big(\psi*\mathcal{H}(g')\big)(\theta)=-\pi\big(g(\theta)-\widehat g(0)\big).
\]
Evaluating at the $\theta_j$, and using the evenness of $\psi$ together with \eqref{20261218_02:04} and \eqref{20261218_02:05}, we obtain, for every $c\in\R$,
\begin{equation} \label{20261221_00:44}
 \sum_{j=1}^N g(\theta_j)-N\,\widehat g(0)
 =-\frac1\pi\int_{\T}\log\big|P(e^{2\pi i\theta})\big|\,
               \big(\mathcal{H}(g')(\theta)-c\big)\,\d\theta.
\end{equation}
Another application of \eqref{20261218_02:05} yields
\begin{align}\label{20261221_01:08}
 \left|\sum_{j=1}^N g(\theta_j)-N\widehat g(0)\right|
 &\le \frac{2h(P)}{\pi}\inf_{c\in\R}\|\mathcal{H}(g')-c\|_\infty =\frac{h(P)}{\pi}\, {\rm osc}\big(\mathcal{H}(g')\big).
\end{align}
This establishes \eqref{20261218_19:20}.

\smallskip

\noindent (ii) Now let $M = {\rm ess\,sup}\big(\mathcal{H}(g')\big)$. Since $\mathcal{H}(g')\in L^p(\R/\Z)$, we have that $\mathcal{H}(g')\in L^1(\R/\Z)$ and 
\begin{equation}\label{20261221_00:51}
\int_{\R/\Z} \mathcal{H}(g')(\theta)\,\d \theta = \widehat{\mathcal{H}(g')}(0) = 0.
\end{equation}
In particular, as $g' \neq 0$, we must have $M >0$. Now rewrite \eqref{20261221_00:44} (with $c=0$), using \eqref{20261218_02:05} and \eqref{20261221_00:51}, as 
\begin{align}\label{20261221_01:04}
 \sum_{j=1}^N g(\theta_j)-N\,\widehat g(0)
 = \frac{M \, \log H(P)}{\pi} -\frac1\pi\int_{\T}\Big( \log H(P) - \log\big|P(e^{2\pi i\theta})\big|\Big) \,
              \big(M - \mathcal{H}(g')(\theta)\big)\,\d\theta.
\end{align}
In the last integral, the first factor is positive for all but finitely many $\theta \in \R/\Z$, since $\big| P\big(e^{2\pi i \theta}\big) \big|^2$ is a trigonometric polynomial that is not constant (it vanishes at $\theta = \theta_1$). If the integral in \eqref{20261221_01:04} were equal to zero, we would need to have $\mathcal{H}(g')(\theta) = M >0$ for a.e.~$\theta \in \T$, which would contradict \eqref{20261221_00:51}. Hence the integral in \eqref{20261221_01:04} is positive and we arrive at the strict inequality \eqref{20261221_00:43}. 
\end{proof}

\noindent {\sc Remark:} There are two important observations to be made with respect to Lemma \ref{Lem3}. In \eqref{20261221_01:08}, the estimate with $c=0$ is what was used in \cite[Eq.~(2.2)]{C_etal_2021}. Having the flexibility here to optimize $c$ in order to replace the $L^{\infty}$-norm of $\mathcal{H}(g')$ by the oscillation gives us an important extra tool for our upcoming estimates in the proof of Theorem \ref{Thm2}. Also, the hypothesis $\sum_{k} |k \widehat{g}(k)| < \infty$ used in  \cite{C_etal_2021} would be too restrictive for some of our test functions here. Lemma \ref{Lem3} weakens this hypothesis in a suitable way.

\smallskip

A rather simple observation, which will be powerful when properly used in combination with Lemma \ref{Lem3}, is the following: given $I \subset \R/\Z$ and a non-negative function $g :\R/\Z \to \R$, we have
\begin{equation}\label{20261221_01:23}
\sum_{j=1}^N g(\theta_j) \geq N(I;P) \, \min_{\theta \in I} g(\theta).
\end{equation} 
A particularly useful way to apply \eqref{20261221_01:23} is when $g$ is a majorant of $\chi_I$, the characteristic function of the interval $I$. This is discussed in \S \ref{Sec_major} below.

\subsection{Majorizing the characteristic function of an interval} \label{Sec_major}  The quantity we ultimately want an upper bound for is $N(I; P) - |I|\,N$, which is the left-hand side of \eqref{20261218_19:20} when $g = \chi_I$. Of course, this particular function does not have the required regularity for Lemma \ref{Lem3}, and hence a natural idea is to construct suitable majorants of $\chi_I$ in order to be in a position to apply Lemma \ref{Lem3}. There is a trade-off between how well one approximates $\chi_I$ and the quality of the estimate one gets, and (near-)optimizing this tension is one of our goals going forward.

\smallskip

Let us lay down the foundations of our framework for such majorants. For each interval $I \subset \R/\Z$ and $\delta >0$, let $I_{\delta}$ be the interval obtained by widening $I$ on either side by $\delta/2$; if $|I| + \delta \geq 1$, then we take $I_{\delta} = \R/\Z$.

\smallskip

Throughout the paper, we let $\mathcal{A}_0$ be the following class of functions $F:\R \to \R$:
\begin{equation}\label{familyA}
\mathcal{A}_0 = \left\{
\begin{array}{l}
{\rm supp}(F) \subseteq [-\tfrac{1}{2},\tfrac{1}{2}];\\
F \in L^p(\R) \ {\rm for \ some} \ 1 < p \leq 2;\\
F \geq0 \ \ {\rm and} \  \int_{\R}F(x)\,\d x = 1;\\
\Hh(F) \in L^{\infty}(\R).
\end{array}
\right.
\end{equation}
Let $F \in \mathcal{A}_0$. For $\delta >0$ let 
$F_{\delta}(x): = \frac{1}{\delta} F\left(\frac{x}{\delta}\right)$, so that $F_{\delta}$ still has integral $1$ and ${\rm supp}(F_{\delta}) \subset [-\frac{\delta}{2},\frac{\delta}{2}]$. Let 
$$f_\delta(\theta) := \sum_{n \in \Z} F_{\delta}(\theta + n)$$
be the periodization of $F_{\delta}$. Note that $\int_{\R/\Z} f_\delta(\theta) \,\d\theta = 1$ and, more generally, $\widehat{f_{\delta}}(k) = \widehat{F_{\delta}}(k) = \widehat{F}(\delta k)$ for all $k \in \Z$. Moreover, $f_{\delta}$ is supported on $[-\frac{\delta}{2},\frac{\delta}{2}]$ modulo $1$. Let $g_{\delta} = \chi_{I_{\delta}} * f_{\delta}$, i.e., 
\begin{equation}\label{20261218_20:17}
g_{\delta}(\theta) = \int_{\T} \chi_{I_{\delta}}(\alpha) f_{\delta}(\theta - \alpha)\,\d \alpha.
\end{equation}
With this construction, observe that 
\begin{align}\label{20261218_21:12}
\chi_I(\theta) \leq g_{\delta}(\theta) 
\end{align}
for all $\theta \in \T$. Note also that $\widehat{g_{\delta}}(0) = \min\{ |I| + \delta,1\}$.

\smallskip

We are now in a position to state our next lemma, which establishes that $g_{\delta}$ has the regularity required by Lemma \ref{Lem3} and computes the Hilbert transform of $g_{\delta}'$ in terms of the Hilbert transform of the original test function $F$. 

\begin{lemma}\label{Lem5}
Let $F \in \mathcal{A}_0$ and $\delta >0$. For $I \subset \T$ write $I_{\delta} = [a,b]$. The real-valued function $g_{\delta}$ defined in \eqref{20261218_20:17} is absolutely continuous on $\R/\Z$, with $g_{\delta}'\in L^p(\R/\Z)$ and $\mathcal{H}(g_{\delta}') \in  L^\infty(\R/\Z)$. Moreover, for a.e.~$\theta \in \T$, we have
\begin{equation*}
 \Hh(g_{\delta}' )(\theta) = \frac{1}{\delta} \sum_{n\in\Z}\left\{\Hh(F)\left(\frac{\theta+n - a}{\delta}\right)  - \Hh(F)\left(\frac{\theta+n - b}{\delta}\right) \right\}.
\end{equation*}
\end{lemma}
\begin{proof} It is clear that $g_{\delta}$ is absolutely continuous, being the integral of an $L^1$-function. From \eqref{20261218_20:17} and the fundamental theorem of calculus, one plainly gets
\begin{equation*}
g_{\delta}'(\theta)  =  f_{\delta}(\theta - a) -  f_{\delta}(\theta - b)
\end{equation*}
for a.e.~$\theta \in \T$. In particular, since $f_{\delta} \in L^p(\T)$, we get that $g_{\delta}' \in L^p(\T)$. 

\smallskip

For the computation of the Hilbert transforms, note that $g_{\delta}$ is the periodization of the function 
$$W_{\delta}(x) := \int_a^b F_{\delta} (x -\alpha)\, \d \alpha\,,$$
which is absolutely continuous and compactly supported on $\R$. Moreover, $W_{\delta}'(x) =  F_{\delta} (x -a) -  F_{\delta} (x -b)$ for a.e.~$x \in \R$, and hence $W_{\delta}' \in L^p(\R)$ since $F_{\delta} \in L^p(\R)$. We are then in a position to use Proposition \ref{Prop3}, getting, for a.e.~$\theta \in \T$,  
\begin{align}\label{20261218_21:08}
\begin{split}
 \Hh(g_{\delta}' )(\theta)&=\sum_{n\in\Z}\Hh(W_{\delta}')(\theta+n) = \sum_{n\in\Z}\Big\{\Hh(F_{\delta})(\theta+n - a)  - \Hh(F_{\delta})(\theta+n - b)\Big\}\\
  &=  \frac{1}{\delta}\sum_{n\in\Z}\left\{\Hh(F)\left(\frac{\theta+n - a}{\delta}\right)  - \Hh(F)\left(\frac{\theta+n - b}{\delta}\right) \right\}.
  \end{split}
\end{align}
Recall that, since $F \in \mathcal{A}_0$, we have $\Hh(F_{\delta}) \in L^{\infty}(\R)$. Also, since $\int_{\R} F_{\delta}(x)\,\d x = 1$, we have $\Hh(F_{\delta})(x) = \frac{1}{\pi x} + O(|x|^{-2})$ for $|x| \geq 1$. From the fact that ${\rm supp}(F_{\delta}) \subset [-\frac{\delta}{2},\frac{\delta}{2}]$, we also know that $\Hh(F_{\delta})$ is continuous for $|x| > \delta$. These observations, when plugged into \eqref{20261218_21:08}, imply that $ \Hh(g_{\delta}' ) \in L^{\infty}(\T)$. This concludes the proof of the lemma. 
\end{proof}

\subsection{Magic functions} There are two particular functions that will be important in this paper. Both of them already appeared in our precursor paper \cite{C_etal_2021}, in connection with a certain extremal problem for the Hilbert transform. 

\smallskip

\begin{figure}  
\includegraphics[scale=0.55]{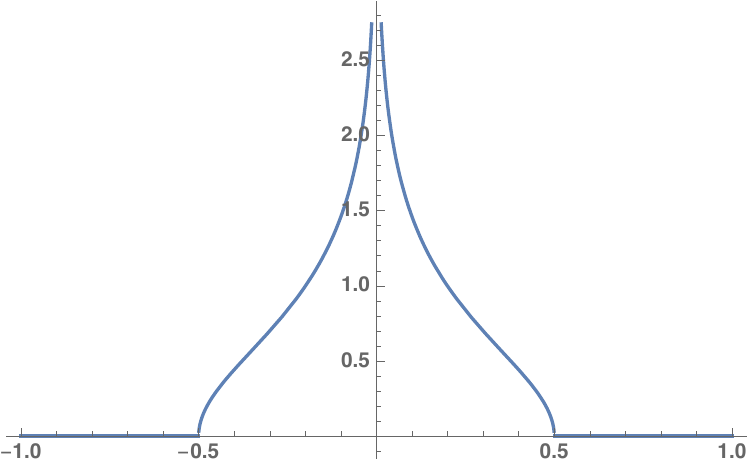}  \qquad 
\includegraphics[scale=0.55]{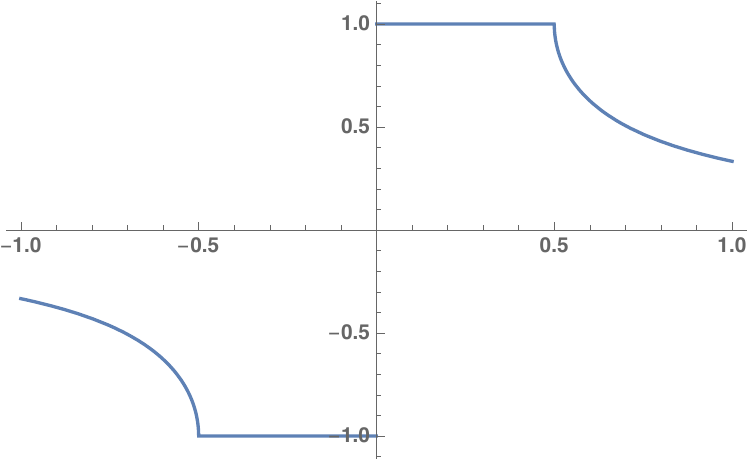}
\caption{On the left, the graph of the magic function $\frak{F}$. On the right, the graph of the Hilbert transform $\mathcal{H}(\frak{F})$.}
	\label{figure_F}
\end{figure}

The first one is the function $\F$ defined in \cite[Eq.~(1.11)]{C_etal_2021} by 
\begin{equation}\label{20261221_21:39}
 \F(x)=\frac2\pi\log\!\left(\frac{1+\sqrt{1-4x^2}}{2|x|}\right),
 \qquad\text{for }0<|x|\le\tfrac12,
\end{equation}
and zero outside $[-\tfrac{1}{2},\tfrac{1}{2}]$. Its Hilbert transform was explicitly computed in \cite[Eq.~(5.8)]{C_etal_2021} using \cite[\S 4.297 Eqs.~8 and 10]{GR}:
\begin{align}\label{20261221_21:43}
\mathcal{H}(\frak{F})(x) = 
\begin{cases} 
{\rm sgn}(x), & \text{if } |x| \leq \tfrac12;\\
\frac{2}{\pi} \arcsin\left(\frac{1}{2x}\right), & \text{if } |x| > \tfrac12.
\end{cases}
\end{align}
Note that $\F\ge0$, $\F\in L^p(\R)$ for all $1\leq p < \infty$, and
$\int_{\R}\F(x)\, \d  x=1$. In particular, $\F \in \mathcal{A}_0$ as in \eqref{familyA}. See Figure \ref{figure_F} for plots of $\F$ and $\Hh(\F)$. 

\smallskip

\begin{figure} 
\includegraphics[scale=0.55]{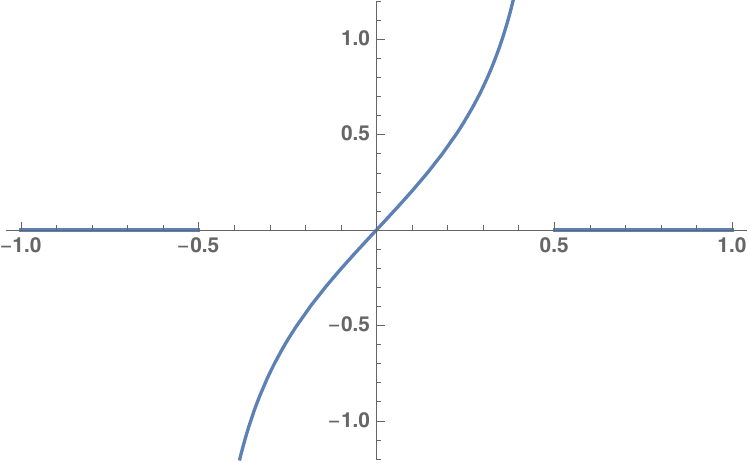}  \qquad 
\includegraphics[scale=0.55]{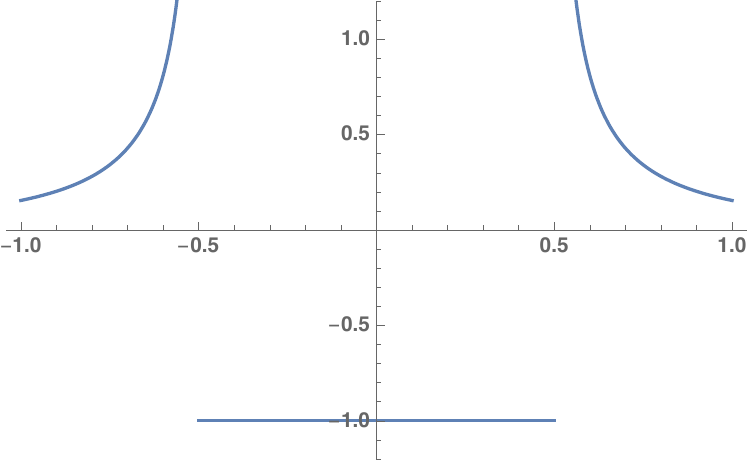}
\caption{On the left, the graph of the magic function $\frak{G}$. On the right, the graph of the Hilbert transform $\mathcal{H}(\frak{G})$.}
	\label{figure_G}
\end{figure}

The second one is a function we call $\mathfrak{G}$, the dual function of $\F$ in the sense of the extremal problem considered in \cite{C_etal_2021}. It is defined in \cite[Eq.~(5.2)]{C_etal_2021} by 
\begin{equation}\label{20261222_17:24}
\qquad \qquad  \ \ \  \frak{G}(x) :=  \frac{2x}{\sqrt{1 - 4x^2}},  \ \   \qquad\text{for } |x| < \tfrac12,
\end{equation}
and zero outside $[-\tfrac{1}{2},\tfrac{1}{2}]$. Its Hilbert transform was computed in \cite[Eq.~(5.5)]{C_etal_2021}:
\begin{equation}\label{20261222_17:27}
\mathcal{H}(\frak{G})(x) = 
\begin{cases} 
-1, & \text{if } |x| < \tfrac12;\\
-1 + \frac{2|x|}{\sqrt{4x^2 -1}}, & \text{if } |x| > \tfrac12.
\end{cases}
\end{equation}
The function $\frak{G}$ is odd, belongs to $L^p(\R)$ for $1 \leq p <2$, and satisfies $\|\frak{G}\|_1 = 1$. See Figure \ref{figure_G} for plots of $\frak{G}$ and $\Hh(\frak{G})$.

\subsection{Reduction to an upper bound and strategy outline} In the situation of Theorems \ref{Thm1} and \ref{Thm2}, observe that if we can prove the upper bounds
\begin{align}\label{20210302_08:13}
N(I; P) - |I|\,N \leq \mathscr{C} \sqrt{N \,h(P)} \ \ \ \ \ {\rm and} \ \ \ \ \ N(I; P) - |I|\,N < \sqrt{2} \sqrt{ N \log H(P)}
\end{align}
for all intervals $I \subset \R/\Z$, we may use the identity
$$N(I; P) - |I|\, N  = |I^c|\, N - N(I^c; P),$$ 
where $I^c$ denotes the complementary interval to $I$, to obtain the corresponding lower bounds. Therefore, it suffices to prove \eqref{20210302_08:13} for a closed interval $I$ with
$N(I; P) - |I|\,N = \mathcal{D}(P )$ (to see that such an interval exists, we may first restrict ourselves to closed intervals whose endpoints are at the angles of the zeros of $P$, and then pick an extremizer among these).

\smallskip

We may assume without loss of generality that 
\begin{equation}\label{20261218_03:27}
\Delta: = \frac{N(I; P)}{N} - |I|  > 0\,,
\end{equation}
since otherwise the inequality is trivial. The interval $I$ may consist of a single point.

\smallskip

One of the main insights in this paper, in comparison to our precursor  \cite{C_etal_2021}, is the idea of dividing the analysis into different regimes. For the proof of Theorem \ref{Thm1}, carried out in Section \ref{Sec_proof_Thm1}, we shall consider two regimes, depending on $\Delta$ and $|I|$, namely:
\begin{enumerate}
\item[I.] $|I| \geq \Delta;$
\item[II.] $|I| < \Delta$.
\end{enumerate}
For the proof of Theorem \ref{Thm2}, carried out in Section \ref{Sec_proof_Thm2}, we shall consider three regimes:
\begin{enumerate}
\item[I.] $|I| \geq \Delta/4;$
\item[II.] $|I| < \Delta/4$ and $\Delta \leq 2/3;$
\item[III.] $|I| < \Delta/4$ and $\Delta > 2/3.$
\end{enumerate}
The cases of equality in Theorem \ref{Thm2} will arise in the third regime.

\smallskip

With this notation, observe that \eqref{20210302_08:13} is equivalent to
\begin{equation}\label{20261220_05:00}
 \frac{h(P)}{N\Delta^2}\geq  \mathscr{C}^{-2} =  0.32306594\ldots  \ \ \ \ \ {\rm and} \ \ \ \ \ \ \frac{\log H(P)}{N \Delta^2} > \frac{1}{2}\,,
\end{equation}
and these are the inequalities we shall be proving. Throughout the rest of the paper, we simplify the notation a bit and denote the length of the interval $I$ by 
$$\ell := |I|.$$

\section{Proof of Theorem \ref{Thm1}} \label{Sec_proof_Thm1}
We recall that the work of Amoroso and Mignotte \cite{AM} presents examples that show that the constant $C$ in \eqref{20210227_14:46} must be at least $\sqrt{2}$. Our focus here is to actually prove the sharp inequality \eqref{20261222_22:42}.

\subsection{The first regime:~long intervals $\ell \geq \Delta$} \label{Sec_3.1} Consider the magic function $\mathfrak{F} \in \mathcal{A}_0$ defined by \eqref{20261221_21:39}. Let
$$\delta = \frac{\Delta}{2} \ \ \ \ \ {\rm and} \ \ \ \ \ c = \frac{\ell + \delta}{\delta} = \frac{2\ell}{\Delta} +1\,,$$
so that $c \geq 3$. From \eqref{20261221_21:43}, observe that $\mathcal{H}(\mathfrak{F})$ is odd, is non-increasing on $(-\infty, 0)$ and on $(0, \infty)$, and $0 < \mathcal{H}(\mathfrak{F})(x) \leq 1$ for $x > 0$. We claim that
\begin{equation}\label{difference}
\mathcal{H}(\mathfrak{F})(x) - \mathcal{H}(\mathfrak{F})(x - c)
\begin{cases}
\leq 0, & \text{if } x < 0 \text{ or } x > c;\\
< \frac43, & \text{if } 0 < x < c.
\end{cases}
\end{equation}
Indeed, if $x < 0$ or $x > c$, then $x - c$ and $x$ have the same sign and $x - c < x$. If $0 < x < c$, then one of the numbers $x$ and $c - x$ is at least $\frac{c}{2} \geq \frac32$, and therefore
$$\mathcal{H}(\mathfrak{F})(x) - \mathcal{H}(\mathfrak{F})(x - c) = \mathcal{H}(\mathfrak{F})(x) + \mathcal{H}(\mathfrak{F})(c - x) \leq 1 + \frac{2}{\pi} \arcsin\big(\tfrac13\big) < 1 + \frac{2}{\pi} \arcsin\big(\tfrac12\big) = \frac43.$$

\smallskip

By a translation in $\R/\Z$, we may assume without loss of generality that $I = \big[\tfrac{\delta}{2}, \ell + \tfrac{\delta}{2}\big]$, and hence $I_{\delta} = [0, \ell + \delta]$. As in \eqref{20261218_20:17}, let $g_\delta = \chi_{I_\delta}*f_\delta$, where $f_\delta$ is the periodization of $\mathfrak{F}_{\delta}$. By Lemma \ref{Lem5}, we get 
\begin{equation}\label{20261221_22:03}
\mathcal{H}(g_\delta')(\theta) = \frac{1}{\delta} \sum_{n \in \Z} \left\{ \mathcal{H}(\mathfrak{F})\big(\tfrac{\theta + n}{\delta}\big) - \mathcal{H}(\mathfrak{F})\big(\tfrac{\theta + n}{\delta} - c\big)\right\}.
\end{equation}
Since $\ell + \delta < \ell + \Delta \leq 1$, at most one $n \in \Z$ satisfies $0 < \theta + n < \ell + \delta$, that is, $0 < \tfrac{\theta + n}{\delta} < c$. Hence, from \eqref{difference} and \eqref{20261221_22:03}, we obtain
\begin{equation}\label{20261221_22:06}
\mathcal{H}(g_\delta')(\theta) < \frac{4}{3\delta} = \frac{8}{3 \Delta}
\end{equation}
for a.e.~$\theta$. Using the fact that $\delta = \Delta/2$ and $g_{\delta} \geq \chi_I$, together with Lemma \ref{Lem3} and \eqref{20261221_22:06}, we get 
\begin{equation*}
\frac12\, N \Delta = N(I;P) - \big(\ell + \delta\big) N \leq \sum_{j=1}^N g_{\delta}(\theta_j) - N \,\widehat{ g_{\delta}}(0) < \frac{8}{3 \pi \Delta} \, \log H(P).
\end{equation*}
This plainly yields our desired inequality
$$\log H(P) > \frac{3\pi}{16}\, N \Delta^2 > \frac12\, N \Delta^2.$$

\subsection{The second regime:~short intervals $\ell < \Delta$} \label{Sec3.2}Assume without loss of generality that $I = [-\ell/2, \ell/2]$. Let $w > 0$ be given by
$$w^2 = \frac{\ell^2}{4} + \frac{\big(\ell + \Delta\big)^2}{\pi^2}.$$
Since $2\ell < \ell + \Delta \leq 1$, we have $w^2 < \frac{1}{16} + \frac{1}{\pi^2} < \frac14$. Define $G:\R \to \R$ and $g:\R/\Z \to \R$ by
$$G(x) := \begin{cases}
\pi \sqrt{w^2 - x^2}, & \text{if } |x| \leq w;\\
0, & \text{if } |x| > w;
\end{cases}
\ \ \ \ \ {\rm and} \ \ \ \ \ g(\theta) := \sum_{n \in \Z} G(\theta + n).$$
The choice of this particular function $G$ is inspired by the magic function $\mathfrak{G}$ defined in \eqref{20261222_17:24}. Indeed, $G$ is absolutely continuous, and for $|x| < w$ we have
$$G'(x) = - \frac{\pi x}{\sqrt{w^2 - x^2}} = - \pi \, \mathfrak{G}\big(\tfrac{x}{2w}\big).$$
In particular, $G' \in L^p(\R)$ for $1 \leq p < 2$. From \eqref{20261222_17:27}, we get 
\begin{align}\label{HG}
\mathcal{H}(G')(x) = - \pi \, \mathcal{H}(\mathfrak{G})\big(\tfrac{x}{2w}\big) =
\begin{cases}
\pi, & \text{if } |x| < w;\\
\pi - \dfrac{\pi |x|}{\sqrt{x^2 - w^2}}, & \text{if } |x| > w.
\end{cases}
\end{align}
In particular, note that $\mathcal{H}(G')(x) < 0$ for $|x| > w$. Now, if $|\theta| < \frac12$ and $n \neq 0$, then $|\theta + n| > \frac12 > w$ and we plainly obtain, using Proposition \ref{Prop3} in the first equality,
$$\mathcal{H}(g')(\theta) = \sum_{n \in \Z} \mathcal{H}(G')(\theta + n) \leq \mathcal{H}(G')(\theta) \leq \pi$$
for a.e.~$\theta \in \T$.  By Lemma \ref{Lem3}, we get 
\begin{equation}\label{case1_upper}
\sum_{j=1}^N g(\theta_j)  - N \, \widehat{g}(0) < \log H(P).
\end{equation}
On the other hand, note that $g \geq 0$ and, by the choice of $w$,
$$g(\theta) \geq \pi \sqrt{w^2 - \tfrac{\ell^2}{4}} = \ell + \Delta \ \ \ \ \ {\rm for} \ \theta \in I.$$
Since $N(I;P) = N \big(\ell + \Delta\big)$ and $\widehat{g}(0) = \widehat{G}(0) = \tfrac{\pi^2 w^2}{2}$, from \eqref{case1_upper} we get
\begin{align*}
\log H(P) & > \sum_{j=1}^N g(\theta_j)  -  N \, \widehat{g}(0) \geq N(I;P)\, \big(\ell+ \Delta\big) - \frac{\pi^2 w^2}{2}\, N \\
& = N \big(\ell + \Delta\big)^2 - \frac{\pi^2 w^2}{2}\, N  = N \left( \frac{\big(\ell + \Delta\big)^2}{2} - \frac{\pi^2 \ell^2}{8}\right) \\
& = \frac12\, N \Delta^2 + N \ell \left( \Delta - \frac{(\pi^2 - 4)}{8}\, \ell \right) \geq \frac12\, N \Delta^2.
\end{align*}
In the last step we used that $\ell  < \Delta$ and that $\pi^2 < 12$. This concludes the proof of Theorem \ref{Thm1}.

\section{Proof of Theorem \ref{Thm2}} \label{Sec_proof_Thm2}
\subsection{The first regime:~long intervals $\ell \geq \Delta/4$} \label{Reg1} Let us start by defining 
$$\delta=2\Delta/5 \ \ \ \ {\rm and} \ \ \ \beta=\ell +\delta.$$ 
After a translation, we may assume without loss of generality that $I=[\delta/2,\beta-\delta/2]$, so that $I_\delta=[0,\beta]$. Under these conditions, we collect here a few inequalities that will be useful in this subsection:
\begin{equation}\label{20261218_04:11}
 \beta+\delta<\ell+\Delta\le1,\qquad
 \frac{\beta}{\delta}\ge\frac{13}{8},\qquad
 \frac{1-\beta}{\delta}\ge\frac32.
\end{equation}

\smallskip

As in \S \ref{Sec_3.1}, we again use the magic function $\mathfrak{F} \in \mathcal{A}_0$ defined by \eqref{20261221_21:39}. As in \eqref{20261218_20:17}, let $g_\delta = \chi_{I_\delta}*f_\delta$, where $f_\delta$ is the periodization of $\mathfrak{F}_{\delta}$. We shorten the notation a bit here and set 
\begin{align}\label{20261219_00:08}
K(x): = \mathcal{H}(\frak{F})(x/\delta) = 
\begin{cases} 
{\rm sgn}(x), & \text{if } |x| \leq \tfrac{\delta}{2};\\
\frac{2}{\pi} \arcsin\left(\frac{\delta}{2x}\right), & \text{if } |x| > \tfrac{\delta}{2};
\end{cases}
\end{align}
and, by Lemma \ref{Lem5}, 
$$v(\theta) := \delta\, \Hh(g_{\delta}' )(\theta) = \sum_{n \in \Z} \big\{ K(\theta + n) - K(\theta + n - \beta)\big\}.$$
In order to use Lemma \ref{Lem3}, we have to bound the oscillation of $v$. The function $v$ is bounded, has jumps at $0$ and $\beta$ modulo $1$, and is continuous elsewhere. 

\begin{lemma}\label{Lem6}
We have: 
\begin{equation}\label{20261220_02:51}
 \max_\theta v(\theta)=v(\delta/2)\qquad {\rm and}\qquad \min_\theta v(\theta)=v(-\delta/2).
\end{equation}
\end{lemma}

\begin{figure} 
\includegraphics[scale=0.55]{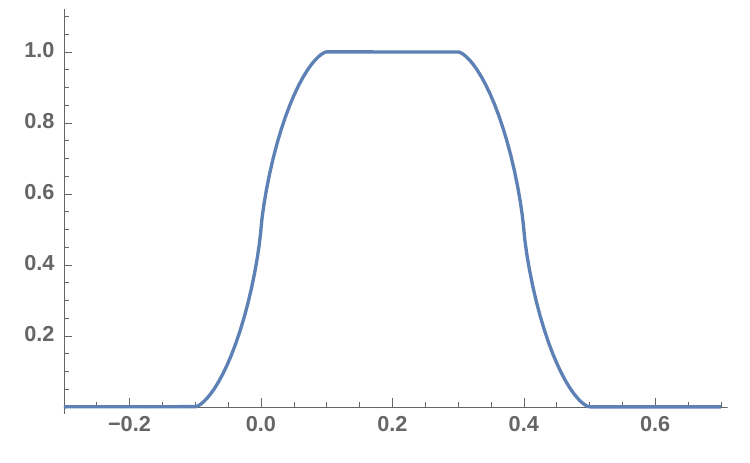}  \qquad 
\includegraphics[scale=0.55]{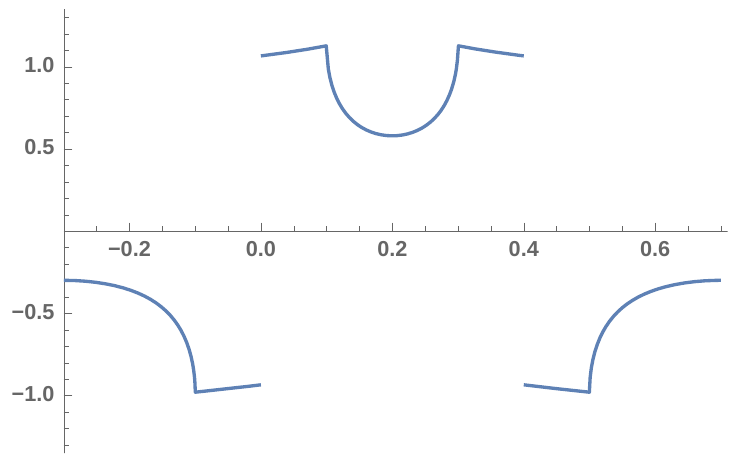}
\caption{On the left, the graph of the function $g_{\delta}$. On the right, the graph of the function $v$.}
	\label{figure_v}
\end{figure}

\begin{proof}
For $u\ge\delta/2$ and $0<s<1$, put
\[
 J_s(u)=\sum_{n\ge0}\big\{K(u+n)-K(u+s+n)\big\}.
\]
From the definition of the Hilbert transform in \eqref{20261219_23:53}, for $u>\delta/2$ we have
\begin{equation*}
 K(u)-K(u+s)=\frac{\delta}{\pi}\int_{-1/2}^{1/2}
 \F(t) \left( \frac{1}{u-\delta t} - \frac{1}{u+s-\delta t}\right)\,\d t.
\end{equation*}
For $|t|\le1/2$, the function $u\mapsto(u-\delta t)^{-1} - (u+s-\delta t)^{-1}$
is non-negative, decreasing, and convex. Thus $J_s$ is non-negative,
decreasing, and convex on $[\delta/2,\infty)$, being continuous at the
left endpoint (this is more easily seen from \eqref{20261219_00:08} directly). Telescoping gives
\begin{equation}\label{20261220_01:05}
 J_s(u)+J_{1-s}(u+s)=K(u).
\end{equation}
Since $K$ is odd, we have $v(\beta-\theta)=v(\theta)$. Moreover, for
$\beta-1+\delta/2\le\theta\le\beta-\delta/2$, we have
\begin{align}\label{20261220_00:59}
\begin{split}
 v(\theta)&=K(\theta)+\sum_{n\ge0}
         \big\{K(\beta-\theta+n)-K(1-\theta+n)\big\} \\
         & \ \ \ \ \  \ \ \ \ \ \ \ \ \ \ \ \   -\sum_{n\ge0}
         \big\{K(1-\beta+\theta+n)-K(1+\theta+n)\big\}\\
 &=K(\theta)+J_{1-\beta}(\beta-\theta)-J_\beta(1-\beta+\theta).
 \end{split}
\end{align}
All three terms in the last line of \eqref{20261220_00:59} are non-decreasing on
$[-\delta/2,\delta/2]$, and hence so is $v$ on this interval. By symmetry, $v$ is non-increasing on
$[\beta-\delta/2,\beta+\delta/2]$. On the remaining intervals of $\T$, using
\eqref{20261220_01:05} in \eqref{20261220_00:59} at $\theta$ and at $\theta-1$, respectively,
we obtain
\begin{align*}
 v(\theta)&=J_{1-\beta}(\theta)+J_{1-\beta}(\beta-\theta)
 \qquad \qquad (\delta/2\le\theta\le\beta-\delta/2),\\
 -v(\theta)&=J_\beta(\theta-\beta)+J_\beta(1-\theta)
 \qquad \qquad (\beta+\delta/2\le\theta\le1-\delta/2).
\end{align*}
Each of the sums of $J$'s above is non-negative and convex, with equal values at the endpoints. Hence
 \begin{align*}
 &0\le v(\theta)\le v(\delta/2)
      \qquad \qquad \ \ (\delta/2\le\theta\le\beta-\delta/2),\\
 &v(-\delta/2)\le v(\theta)\le0
      \qquad \qquad (\beta+\delta/2\le\theta\le1-\delta/2).
 \end{align*}
This proves \eqref{20261220_02:51}. See Figure \ref{figure_v} for a plot of $v$.
\end{proof}

Since $v$ is continuous at $\pm\delta/2$, the extrema in \eqref{20261220_02:51} are also the essential supremum and infimum.  By \eqref{20261220_01:05} and monotonicity, we see that
\begin{align}\label{20261220_03:34}
0\le J_s(u_1)-J_s(u_2)\le K(u_1)-K(u_2)\qquad(\delta/2\le u_1\le u_2).
\end{align}
From \eqref{20261220_02:51}, \eqref{20261220_00:59}, and \eqref{20261220_03:34}, we get the following upper bound for the oscillation of $v$:
\begin{align}\label{20261220_04:52}
 {\rm osc}(v)& = v(\delta/2) - v(-\delta/2) \notag\\
 & = \big(K(\delta/2)+J_{1-\beta}(\beta-\delta/2)-J_\beta(1-\beta+\delta/2)\big) -  \big(K(-\delta/2)+J_{1-\beta}(\beta+\delta/2)-J_\beta(1-\beta-\delta/2)\big) \notag \\
 & \le 2+\big(K(\beta-\delta/2)-K(\beta+\delta/2)\big)+\big(K(1-\beta-\delta/2)-K(1-\beta+\delta/2)\big) \notag \\
 &\le 2+\frac2\pi\left\{\arcsin\frac49-\arcsin\frac4{17}
                 +\arcsin\frac12-\arcsin\frac14\right\}<2.315.               
\end{align}
In the last step above we used \eqref{20261218_04:11}, \eqref{20261219_00:08}, and the fact that $K(u)-K(u+\delta)$ is
decreasing for $u>\delta/2$. 

\smallskip

Recalling that $\delta = 2 \Delta/5$, $g_{\delta} \geq \chi_I$, $\widehat{g_{\delta}}(0) = \ell + \delta$, and ${\rm osc}(\Hh (g_{\delta}')) = {\rm osc}(v) / \delta$, from Lemma \ref{Lem3} we have
\begin{align}\label{20261220_0507}
\frac{5h(P)}{2\pi\Delta}  \, {\rm osc}(v) & \geq \sum_{j=1}^N g_{\delta}(\theta_j)  -  N \, \widehat{g_{\delta}}(0) \geq N(I;P) - N( \ell + \delta) = \frac{3N \Delta}{5}.
\end{align}
Rearranging the terms in \eqref{20261220_0507} and using \eqref{20261220_04:52}, we arrive at the desired bound
\begin{equation*}
 \frac{h(P)}{N\Delta^2}\geq \frac{6\pi}{25\cdot {\rm osc}(v) } >\frac{6\pi}{25\cdot2.315}>0.325> \mathscr{C}^{-2} .
\end{equation*}
This concludes the proof in this case. 

\subsection{The second regime:~short intervals $\ell < \Delta/4$ with $\Delta \leq 2/3$} \label{Reg2} By a translation, we may assume without loss of generality that $I=[-\ell/2,\ell/2]$. In this subsection, we shall use an even function $\Phi$ for
which $\Hh(\Phi')$ is constant on each third of $[-1/2,1/2]$. As in \S\ref{Sec3.2}, this is also related to the magic function $\mathfrak{G}$ defined in \eqref{20261222_17:24}, as we shall see in the proof of Lemma \ref{Lem7_HT} below. For $|x|\le1/2$ let
\begin{equation}\label{Phi}
 \Phi(x)=\frac1\pi\int_{|x|}^{1/2}
 \log\left|\frac{4\sqrt2\,t+\sqrt{1-4t^2}}
                  {4\sqrt2\,t-\sqrt{1-4t^2}}\right|\d t\,,
\end{equation}
and let $\Phi(x)=0$ otherwise. The integrand is positive for
$0<t<1/2$ and has a logarithmic singularity at $1/6$. Hence $\Phi$
is even, non-negative, and decreasing on $[0,1/2]$. Moreover,
$\Phi$ is absolutely continuous and $\Phi'\in L^p(\R)$ for all $1 \leq p < \infty$. 

\smallskip

First, we present an auxiliary result with the properties of $\Phi$ that will be useful in our context.

\begin{lemma}\label{Lem7_HT}
Let $\gamma=\frac{2}{\pi} \arctan\sqrt{\frac{1}{8}}  = \frac{2}{\pi}\arcsin \frac{1}{3}$. Then
\begin{equation}\label{transform}
 \Hh(\Phi')(x)=
\begin{cases}
 1-\gamma, & \text{if } |x|<1/6;\\
 -\gamma, & \text{if } 1/6<|x|\le1/2;\\
 \displaystyle\frac2\pi\arctan\sqrt{\frac{4x^2-1}{32x^2}}-\gamma, & \text{if } |x|>1/2
\end{cases}
\end{equation}
for a.e.~$x\in\R$. Moreover, we have
\begin{equation}\label{mom}
 \Phi(0)=\frac{2}{3\pi}\log(1+\sqrt2)
 \qquad {\rm and}\qquad
 \int_{\R}\Phi(x)\,\d x=\frac{\sqrt2}{18}.
\end{equation}
\end{lemma}
\begin{proof}
Recall the function $\mathfrak{G}$  defined in \eqref{20261222_17:24}. Put $a(t)=\sqrt{9-t^2}$, so that $1\le a(t)\le3$ for $0\le t\le\sqrt8$. We first claim that \eqref{Phi} gives
\begin{equation}\label{dilates}
 \Phi'(x)=-\frac2\pi\int_0^{\sqrt8}
             \mathfrak G\big(a(t)x\big)\,\frac{\d t}{a(t)}
\end{equation}
for a.e.~$x\in\R$. Indeed, since $\Phi'$ is odd and supported in $[-1/2,1/2]$, it suffices to consider $0<x<1/2$,
$x\ne1/6$. Writing $b=9-1/(4x^2)$ and $b_+=\max\{b,0\}$, we have
$a(t)\,x<1/2$ if and only if $t^2>b$, and therefore
\begin{align*}
 \int_0^{\sqrt8}\mathfrak G\big(a(t)x\big)\,\frac{\d t}{a(t)} & =\int_{\sqrt{b_+}}^{\sqrt8}\frac{\d t}{\sqrt{t^2-b}} =  \log \frac{\big(\sqrt8+\sqrt{8-b}\big)}{\sqrt{|b|}} = \frac12\log\left|\frac{\sqrt8+\sqrt{8-b}}{\sqrt8-\sqrt{8-b}}\right|\\
 &=\frac12\log\left|\frac{4\sqrt2\,x+\sqrt{1-4x^2}}
                          {4\sqrt2\,x-\sqrt{1-4x^2}}\right|.
\end{align*}
Here we used the primitive $\log(t+\sqrt{t^2-b})$, whose value
at the lower endpoint is $\tfrac12\log|b|$ in both cases ($b>0$ and $b<0$). This verifies \eqref{dilates}.

\smallskip

We now claim that we can take the Hilbert transform under the integral sign in \eqref{dilates}. To see this, recall that $\mathfrak G \in L^p(\R)$ for all $1 \leq p <2$ and observe that the map $t \mapsto \mathfrak{G}\big(a(t)\,\cdot\big) /a(t)$ is continuous from $[0,\sqrt{8}]$ to $L^p(\R)$ for $1 \leq p < 2$. In particular, for each fixed $1 \leq p < 2$, $\|\mathfrak{G}\big(a(t)\,\cdot\big) /a(t)\|_p$ is uniformly bounded for $t \in [0,\sqrt{8}]$. Since the Hilbert transform is a bounded operator on $L^p(\R)$ for $1 < p \leq 2$, we also find that for each fixed $1 < p < 2$, $\|\Hh\big(\mathfrak{G}\big(a(t)\,\cdot\big)\big) /a(t)\|_p$ is uniformly bounded for $t \in [0,\sqrt{8}]$. The latter claim can alternatively be seen directly from \eqref{20261222_17:27}, from which we can also infer that $\|\Hh\big(\mathfrak{G}\big(a(t)\,\cdot\big)\big) /a(t)\|_p$ is uniformly bounded for $t \in [0,\sqrt{8}]$ for $p=1$. With this in mind, the identity 
\begin{align}\label{20261222_20:57}
\Hh\left(\int_0^{\sqrt8}
             \mathfrak G\big(a(t) \cdot \big)\,\frac{\d t}{a(t)}\right)(x)  = \int_0^{\sqrt8}
              \Hh(\mathfrak{G})\big(a(t)x \big)\,\frac{\d t}{a(t)}
\end{align}
follows, for instance, by comparing their Fourier transforms using \eqref{20210301_09:24} and Fubini's theorem, whose application is justified by the boundedness conditions described in the paragraph above.

\smallskip

Since $\Hh$ commutes with positive dilations, and since
$2a(t)|x|/\sqrt{4a(t)^2x^2-1}=a(t)/\sqrt{b-t^2}$ when $a(t)|x|>1/2$, we may use \eqref{dilates}, \eqref{20261222_20:57}, and \eqref{20261222_17:27} to obtain, with $\gamma=(2/\pi)\arcsin(1/3)$ and $b$ as above,
\begin{align*}
 \Hh(\Phi')(x)
 &=\frac2\pi\int_0^{\sqrt8}-\Hh(\mathfrak G)\big(a(t)x\big)\,\frac{\d t}{a(t)}=\frac2\pi\int_0^{\sqrt8}\frac{\d t}{\sqrt{9-t^2}}
   -\frac2\pi\int_{\substack{0<t<\sqrt8\\ t^2<b}}
                         \frac{\d t}{\sqrt{b-t^2}}\\
 &=1-\gamma-
 \begin{cases}
 0, & \text{if } b<0;\\
 1, & \text{if } 0<b\le8;\\
 \displaystyle\frac2\pi\arcsin\sqrt{\frac8b}, & \text{if } b>8.
\end{cases}
\end{align*}
In the last step we used
$(2/\pi)\arcsin(\sqrt8/3)=1-(2/\pi)\arcsin(1/3)=1-\gamma$.
Since $b=0$ at $|x|=1/6$, $b=8$ at $|x|=1/2$, and for $b>8$
\[
 \frac\pi2-\arcsin\sqrt{\frac8b}
 =\arctan\sqrt{\frac{b-8}{8}}
 =\arctan\sqrt{\frac{4x^2-1}{32x^2}},
\]
we arrive at \eqref{transform}. See Figure \ref{figure_Phi} for plots of $\Phi$ and $\mathcal{H}(\Phi')$.

\begin{figure} 
\includegraphics[scale=0.55]{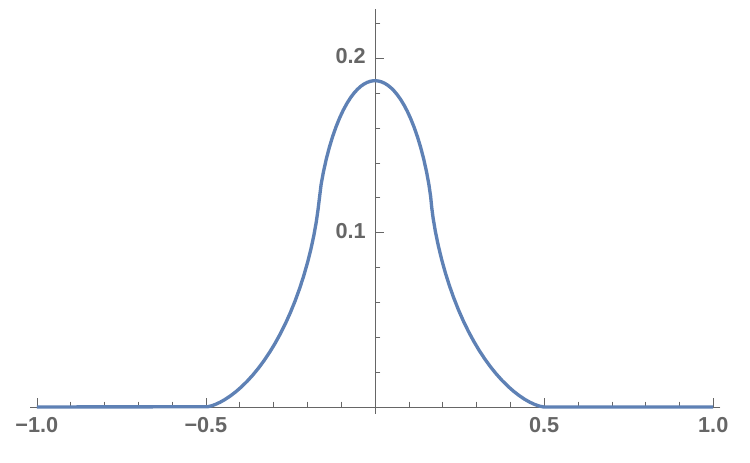}  \qquad 
\includegraphics[scale=0.55]{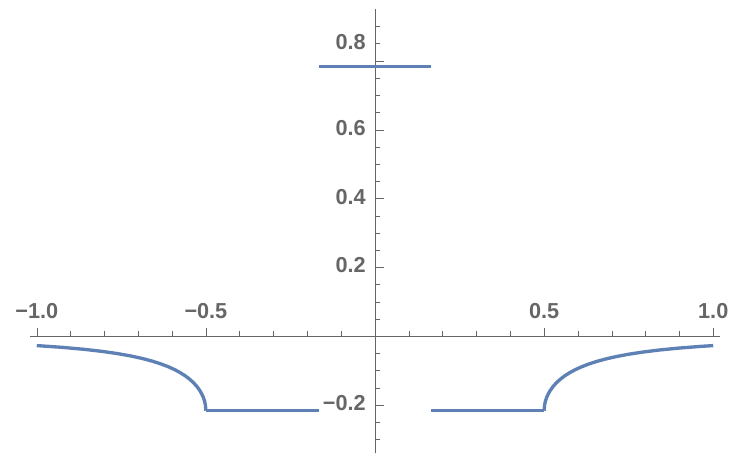}
\caption{On the left, the graph of the function $\Phi$. On the right, the graph of the Hilbert transform $\mathcal{H}(\Phi')$.}
	\label{figure_Phi}
\end{figure}

\smallskip

For $a\ge1$ and $0\le x\le1/2$, we have
\[
 \int_x^{1/2}\mathfrak G(ay)\,\d y
 =\frac1{2a}\big(1-4a^2x^2\big)_+^{1/2},
\]
where $u_+=\max\{u,0\}$. Since $\Phi(1/2)=0$, integrating
\eqref{dilates} over $[x,1/2]$ and using Fubini's theorem gives,
for $0\le x\le 1/2$, 
\[
 \Phi(x)=-\int_x^{1/2}\Phi'(y)\,\d y
 =\frac2\pi\int_0^{\sqrt8}\int_x^{1/2}\mathfrak G\big(a(t)y\big)\,\d y\,\frac{\d t}{a(t)}
 =\frac1\pi\int_0^{\sqrt8}\big(1-4a(t)^2x^2\big)_+^{1/2}\,\frac{\d t}{a(t)^2}.
\]
Since $\Phi$ is even, this identity holds for all $x\in\R$. Hence
\[
 \Phi(0)=\frac1\pi\int_0^{\sqrt8}\frac{\d t}{9-t^2}
 =\frac{2}{3\pi}\log(1+\sqrt2).
\]
Moreover, since $\int_\R\big(1-4a^2x^2\big)_+^{1/2}\,\d x=\pi/(4a)$ for $a>0$, it follows that
\[
 \int_\R\Phi(x)\,\d x
 =\frac14\int_0^{\sqrt8}\frac{\d t}{(9-t^2)^{3/2}}
 =\frac14\left[\frac{t}{9\sqrt{9-t^2}}\right]_0^{\sqrt8}
 =\frac{\sqrt2}{18}.
\]
This proves \eqref{mom} and concludes the proof of the lemma.
\end{proof}

We now let
\[
 g(\theta):=\Delta\sum_{n\in\Z}\Phi\!\left(\frac{\theta+n}{\Delta}\right).
\]
Since $\Phi$ is even and decreasing on $[0,1/2]$, we have 
\begin{equation}\label{20261222_09:07}
g(\theta) \geq \Delta \Phi\!\left(\frac{\theta}{\Delta}\right) \geq \Delta \Phi\!\left(\frac{\ell}{2\Delta}\right)
\end{equation} 
for all $\theta \in I$. Hence, recalling that $N(I;P)/N = \ell + \Delta$, from \eqref{20261222_09:07} we have
\begin{equation}\label{point}
 \frac1N\sum_{j=1}^N g(\theta_j)-\widehat g(0)
 \ge \Delta(\Delta+\ell)\Phi\!\left(\frac{\ell}{2\Delta}\right)
       -\Delta^2 \,\widehat{\Phi}(0).
\end{equation}

We require a second auxiliary result. 
\begin{lemma}
Under the hypotheses of this regime, we have 
\begin{equation}\label{chord}
 (\Delta+\ell)\Phi\!\left(\frac{\ell}{2\Delta}\right)\ge\Delta\Phi(0).
\end{equation}

\end{lemma}
\begin{proof}
We have $\Phi'(0)=0$ and
\[
 -\Phi''(t)=\frac{8\sqrt2}{\pi(1-36t^2)\sqrt{1-4t^2}}
 \qquad(0<t<1/6).
\]
Thus $-\Phi'$ is increasing and convex on $[0,1/6)$. Hence
\begin{equation}\label{20261220_16:40}
 \Phi(0)-\Phi(x)\le-\frac{x}{2}\Phi'(x)
       \le-\frac{x}{2}\Phi'(1/8)\qquad(0\le x\le1/8).
\end{equation}
Take $x=\ell/(2\Delta)<1/8$. Since $\Delta+\ell < 5\Delta/4$, from \eqref{20261220_16:40} we get
\[
 (\Delta+\ell)\left\{\Phi(0)-\Phi\!\left(\frac{\ell}{2\Delta}\right)\right\}
 \le-\frac{5\ell}{16}\Phi'(1/8)\le\ell\,\Phi(0),
\]
where the last inequality follows from
\[
 -\frac5{16}\Phi'(1/8)
 =\frac5{16\pi}\log\frac{\sqrt{15}+2\sqrt2}{\sqrt{15}-2\sqrt2}
 =0.18489\ldots<0.18703\ldots=\frac{2}{3\pi}\log(1+\sqrt2)=\Phi(0).
\]
This proves \eqref{chord}.
\end{proof}

In order to estimate ${\rm osc}(\Hh(g'))$, let
\[
 U(x)=-\Hh(\Phi')\!\left(\frac{x}{\Delta}\right)
 =\gamma-\frac2\pi\arctan\sqrt{\frac{4x^2-\Delta^2}{32x^2}}
 \qquad(x\ge1/2).
\]
Since $\Delta\le1$, this function is positive and decreasing, and
$U(x)=O(x^{-2})$ as $x\to\infty$. By Proposition \ref{Prop3} and the evenness of $\Hh(\Phi')$, we have
\begin{equation}\label{tails}
 \Hh(g')(\theta)=\Hh(\Phi')\!\left(\frac{\theta}{\Delta}\right)
     -\sum_{n\ge1}\big\{U(n-\theta)+U(n+\theta)\big\}
 \qquad\text{for a.e.~}|\theta|\le1/2.
\end{equation}
For $|\theta|\le1/2$ and $n\ge1$,
\begin{equation}\label{20261221_09:53}
 U(n)+U(n+\tfrac12)\le U(n-\theta)+U(n+\theta)
       \le U(n-\tfrac12)+U(n).
\end{equation}
By \eqref{transform}, the first term on the right-hand side of \eqref{tails} has oscillation
one. Hence, using that $\Delta\le2/3$, from \eqref{tails} and \eqref{20261221_09:53}, we get
\begin{align}\label{20261222_13:51}
\begin{split}
 {\rm osc}\big(\Hh(g')\big)
 &\le1+\sum_{n\ge1}\big\{U(n-\tfrac12)-U(n+\tfrac12)\big\}\\
 &=1+U(\tfrac12)
 \le 1+\frac2\pi\left(\arctan \sqrt{\frac{1}{8}}-\arctan\sqrt{\frac5{72}}\right).
 \end{split}
\end{align}
By Lemma \ref{Lem3}, combined with \eqref{mom}, \eqref{point}, and
\eqref{chord}, we arrive at
\begin{align}\label{20261222_13:54}
\begin{split}
\frac{h(P)}{\pi N }\, {\rm osc}\big(\mathcal{H}(g')\big) & \geq  \frac1N\sum_{j=1}^N g(\theta_j)-\widehat g(0) \geq \Delta(\Delta+\ell)\Phi\!\left(\frac{\ell}{2\Delta}\right)
       -\Delta^2\,\widehat{\Phi}(0)\\
       & \geq \Delta^2 \left(\Phi(0) - \widehat{\Phi}(0)\right) = \Delta^2 \left(\frac{2}{3\pi}\log(1+\sqrt{2}) -  \frac{\sqrt{2}}{18}\right).
 \end{split}
\end{align}  
Rearranging terms in \eqref{20261222_13:54}, and using \eqref{20261222_13:51}, yields our desired inequality
\begin{equation}\label{case2}
 \frac{h(P)}{N\Delta^2}\ge
 \frac{\frac23\log(1+\sqrt2)-\frac{\pi\sqrt2}{18}}
 {1+\frac2\pi\left(\arctan \sqrt{\frac{1}{8}}-\arctan\sqrt{\frac5{72}}\right)}
 =0.323816\ldots>\mathscr{C}^{-2}.
\end{equation}

\subsection{The third regime:~short intervals $\ell < \Delta/4$ with $\Delta > 2/3$} In this regime, we proceed with a more direct bound for $h(P)$, unlike in the previous regimes, where we used Lemma \ref{Lem3}.

\smallskip

\begin{figure} 
\includegraphics[scale=0.55]{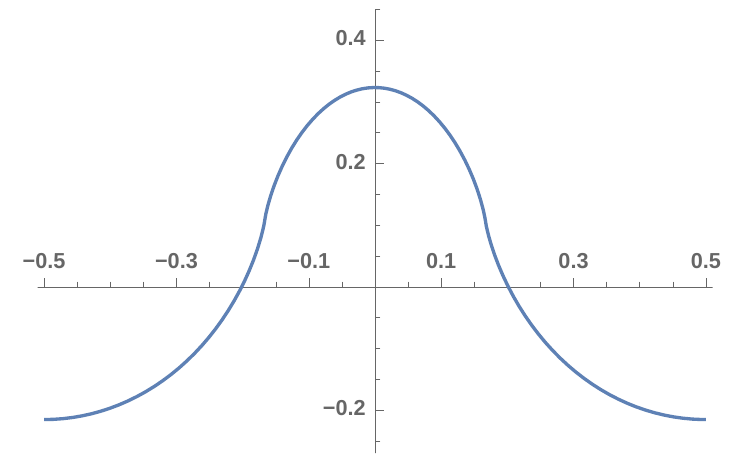}  
\caption{The graph of the function $\nu$.}
	\label{figure_nu}
\end{figure}

In this case, note that $5\ell<\ell+\Delta\le1$. As before, we take $I=[-\ell/2,\ell/2]$.
Observe that $\psi$ defined in \eqref{20261220_17:48} is negative precisely in the interval $(-1/6,1/6)$ modulo $1$. Let us define
\[
 \nu(t):= -\psi*\chi_{(-\frac{1}{6}, \frac{1}{6})}(t) = -\int_{t-1/6}^{t+1/6}\psi(\theta)\,\d\theta.
\]
See Figure \ref{figure_nu} for a plot of $\nu$. By \eqref{20261218_02:05}, \eqref{20261218_02:04}, and the evenness of $\psi$,
\begin{equation}\label{final}
 h(P)\ge -\int_{-1/6}^{1/6}\log\big|P(e^{2\pi i\theta})\big|\,\d\theta
       =\sum_{j=1}^N \nu (\theta_j).
\end{equation}
The function $\nu$ is even, periodic, and absolutely continuous. For
$0\le t\le1/2$, we have
\[
 \sin^2\!\pi(t+1/6)-\sin^2\!\pi(t-1/6)
 =\sin(2\pi t)\sin(\pi/3)\ge0.
\]
Thus $\nu'(t)=\psi(t-1/6)-\psi(t+1/6)\le0$ a.e.~on $[0,1/2]$.
Since $\widehat\psi(0)=0$, it follows from \eqref{20210302_10:20} that
\begin{equation}\label{20261220_19:11}
 \nu(0)=-\int_{-1/6}^{1/6}\psi(\theta)\,\d \theta
     =\int_{\T}\log^+\big|e^{2\pi i\theta} - 1\big|\,\d \theta= \mathscr{C}^{-2}.
\end{equation}
Since $\psi$ is even, we also get $0 = \widehat\psi(0)= -\nu(1/2) - 2\nu(1/6)$, and hence
\begin{equation}\label{20261220_19:12}
\nu(1/2) = - 2\nu(1/6).
\end{equation}
In addition, using the relation $\psi(2\theta)= \psi(\theta) + \psi(\theta + \frac12)$, we get
\begin{equation}\label{20261220_19:13}
 - \nu(1/6) = 2\int_0^{1/6}\psi(2\theta)\,\d\theta
= 2\int_0^{1/6}\{\psi(\theta)+\psi(\theta+1/2)\}\, \d \theta = -\nu(0) - \nu(1/2).
\end{equation}
From \eqref{20261220_19:11}, \eqref{20261220_19:12}, and \eqref{20261220_19:13}, we arrive at 
 $$\nu(1/6)=\mathscr{C}^{-2}/3 \ \ \ {\rm and} \ \ \  \nu(1/2)=-2\,\mathscr{C}^{-2}/3.$$

\smallskip

For $0<t<1/6$, the function
\[
 -\nu''(t)=\frac{2\sqrt3\,\pi}{1-4\sin^2(\pi t)}
\]
is increasing. Since $\nu'(0)=0$, the function 
\[
\frac{\mathscr{C}^{-2}-\nu(t)}{t^2} =  \frac{\nu(0)-\nu(t)}{t^2}=\int_0^1(1-u)\big(-\nu''(ut)\big)\,\d u
\]
is also increasing for $0<t<1/6$. The quotient tends to $36(\mathscr{C}^{-2}-\nu(1/6))=24\mathscr{C}^{-2}$ as $t\to1/6$ from below.
Consequently,
\begin{equation}\label{20261222_14:38}
 \nu(t)\ge \mathscr{C}^{-2}(1-24t^2)\qquad (0\le t\le1/6).
\end{equation}
Since $\ell/2<1/6$, we use \eqref{20261222_14:38} to get 
\[
 \nu(\theta_j)\ge
\begin{cases}
 \nu(\ell/2)\ge \mathscr{C}^{-2}(1-6\ell^2), & \text{if } \theta_j\in I;\\
 \nu(1/2)=-2\,\mathscr{C}^{-2}/3, & \text{if } \theta_j\notin I.
\end{cases}
\]

\smallskip

Inserting these bounds in \eqref{final} gives
\begin{align}\label{20261220_19:53}
\begin{split}
 \frac{h(P)}N-\mathscr{C}^{-2}\Delta^2
 &\ge \mathscr{C}^{-2}\left\{(\Delta+\ell)(1-6\ell^2)-\tfrac23(1-\Delta-\ell)-\Delta^2\right\}\\
 &= \mathscr{C}^{-2}\left\{(1-\Delta)\big(\Delta-\tfrac23\big)
    +\ell\big(\tfrac53-6\ell(\Delta+\ell)\big)\right\}\ge0,
    \end{split}
\end{align}
since $2/3<\Delta\le1$ and $6\ell(\Delta+\ell)\le6/5<5/3$. This completes the proof of \eqref{20261220_05:00} in this case. 

\smallskip

Recall that we chose a closed interval $I$ with $N(I;P)-N|I|=\D(P)$. Equality in Theorem \ref{Thm2} can only come from \eqref{20261220_19:53}, since the final inequalities in \S \ref{Reg1} and \S\ref{Reg2} were strict. This requires $\Delta=1$, and hence $\ell=0$ and $N(I;P)=N$.
Thus all the angles coincide, and the strict inequality in \S \ref{Schur} forces all the zeros to lie on the unit circle.
Conversely, for $P(z)=(z-\zeta)^N$ with $|\zeta|=1$, we have $\D(P)=N$
and $h(P)=N \mathscr{C}^{-2}$ by \eqref{20210302_10:20}. This completes the proof of
Theorem \ref{Thm2}.

\section*{Acknowledgments}
Part of this paper was written while the authors were attending the American Institute of Mathematics (AIM) workshop ``Probabilistic methods, random matrices, and $L$-functions." We thank AIM for the hospitality. MBM was supported in part by NSF grant DMS-2401461.

\subsection*{AI Statement} The harmonic analysis framework of this paper is due to the authors. In the early stages of this research, large language models (OpenAI's ChatGPT and Anthropic's Claude) were used to explore possible variants of this framework, including the use of different test functions in different ranges. The entirety of the paper, including all of the mathematical arguments, was written by the authors.

\end{document}